\documentclass[10pt]{amsart}
\usepackage{amsmath,amsfonts, mathtools,amssymb,latexsym,amssymb,amsthm,adjustbox,mathrsfs,amsbsy, bm,tikz-cd,indentfirst, makecell,graphicx, verbatim, hyperref, enumerate,xy}

\usepackage[top=1in,bottom=1.3in,left=1.1in,right=1.1in]{geometry}
               
\theoremstyle{plain}
\newtheorem{theorem}{Theorem}[section]
\newtheorem{lemma}[theorem]{Lemma}

\newtheorem{proposition}[theorem]{Proposition}
\newtheorem{remark}[theorem]{Remark}
\newtheorem{definition}[theorem]{Definition}
\newtheorem{notation}[theorem]{Notation}

\newtheorem{example}[theorem]{Example}
\newtheorem{setup}[theorem]{Setup}
\newtheorem{point}[theorem]{}

\newcommand{\m}{\mathfrak{m}}

\newcommand{\n}{\mathfrak{n}}

\newcommand{\Ass}{\operatorname{Ass}}

\newcommand{\Spec}{\operatorname{Spec}}
\newcommand{\CMS}{\operatorname{\underline{CM}}}

\newcommand{\pdim}{\operatorname{pdim}}

\newcommand{\Hom}{\operatorname{Hom}}

\newcommand{\Ext}{\operatorname{Ext}}
\newcommand{\Tor}{\operatorname{Tor}}

\usepackage{graphicx}
\usepackage{subfigure}
\usepackage{epsfig}
\usepackage{epstopdf}
\usepackage{float} 
\theoremstyle{plain}

\usepackage{xcolor}
\usepackage{titlesec}

\titleformat{name=\section}{}{\thetitle.}{0.5em}{\centering\scshape\large}

\title[Invariance of Homological Degrees over Hypersurfaces]{\small Invariance of Homological Degrees over Hypersurfaces}

\author{\textsc{Satyabrata Paul, Tony J. Puthenpurakal}}
\address{Department of Mathematics, IIT Bombay, Powai, Mumbai 400076, India}
\email{satyabratapaul2357@gmail.com, tputhen@gmail.com}

\date{\today}

\begin{document}

\begin{abstract} Let $(A,\m,k)$ be a hypersurface local ring of dimension $d\ge 1$, with residue field $k$ infinite. Let $I$ be a generic complete intersection ideal of height $(d-1)$. We prove the existence of an integer $r_I\geq -1$, depending only on $I$, such that for every non-free maximal Cohen--Macaulay (MCM) $A$-module $M$, the polynomial-type functions
\begin{align*}
     n \longmapsto \lambda(\Tor_1^A(M\oplus \Omega M,A/I^{n+1}),\\
     n \longmapsto \lambda(\Ext^1_A(M\oplus \Omega M,A/I^{n+1}),
 \end{align*}
all have degree $r_I$. Two essential ingredients in our argument are the classification of thick subcategories of the stable category of MCM $A$-modules, established by Takahashi (see \cite[Theorem 6.6]{thickcmA}), and the $2$-periodicity of MCM $A$-modules over hypersurface local rings, due to Eisenbud (see \cite[Theorem 6.1]{2period}).

\end{abstract}

\maketitle

\section{Introduction} 
Throughout this paper, all rings are commutative, Noetherian, local rings with unity, and all modules considered are finitely generated, unless otherwise specified. We follow the terminology and notation of \cite{Bruns and Herzog}. Unless stated otherwise, $(A,\m,k)$ denotes a local ring with maximal ideal $\m$ and residue field $k$. For an $A$-module $X$ of finite length, we write $\lambda(X)$ for its length.
\medskip

The purpose of this paper is to study the degrees of the eventual Hilbert polynomials arising from the torsion and extension functors. We begin by recalling the classical Hilbert--Samuel theorem. Let $M$ and $N$ be finitely generated $A$-modules, and let $I$ be an ideal of $A$. If $\lambda(M/IM)<\infty$, then the function $(
n\longmapsto \lambda(M/I^nM))$ agrees, for all sufficiently large $n$, with a polynomial in $n$, called the \textit{Hilbert-Samuel polynomial} of $M$ with respect to $I$. Moreover, its degree is equal to the Krull dimension of $M$. A natural question is whether analogous polynomial behavior occurs for homological functors. In this direction, Kodiyalam proved a far-reaching generalization of the Hilbert-Samuel theorem. More precisely, for every integer $i\geq 1$, he showed that if $\lambda(M\otimes_A N)<\infty$, then the function $
\big(n\longmapsto \lambda\big(\Tor_i^A(M,N/I^nN)\big)\big)
$ is eventually given by a polynomial in $n$; see \cite[Theorem 2]{Kodi}. Subsequently, Theodorescu established analogous results for both $\Tor$ and $\Ext$. Namely, assuming that $\lambda\big(\Tor_i^A(M,N/I^{n+1}N)$ and $
\lambda\big(\Ext_A^i(M,N/I^{n+1}N)\big)
$ are finite for all sufficiently large $n$, he proved that the corresponding functions are eventually polynomial. In addition, he obtained upper bounds for the degrees of these polynomials and provided a certain condition under which the upper bounds are attained; see \cite[Corollary 4]{E.Theodorescu}.
\medskip

Despite these results, the precise determination of the degrees of the resulting Hilbert polynomials remains a delicate problem. In particular, the condition given by Theodorescu for the attainment of the upper bounds can be difficult to verify in concrete situations. Several authors have therefore investigated conditions under which the maximal possible degree is attained; see \cite{CKST,IP,KP,KT,Hilbertcoefficient,PZ}. Nevertheless, even in situations where eventual polynomiality is known, the degree of the polynomial may be difficult to determine; see, for example, \cite{IP,KT}. At the other extreme, the corresponding polynomial functions may vanish identically; see \cite[Remark 20]{Hilbertcoefficient} and \cite[Example 2.6]{PZ}.
\medskip

These observations suggest that, beyond the eventual polynomial behavior of these functions, a more refined understanding of the possible degrees of the associated Hilbert polynomials for $\Tor$ and $\Ext$ is desirable. The main aim of this paper is to contribute to this problem by investigating the behavior of these degrees in a suitable homological setting.

\medskip

Recall, $A$ is said to be \textit{hypersurface} if its $\m$-adic completion $\widehat{A}$ can be expressed as $Q/(f)$ for some regular local ring $(Q,\n)$ with $f\in \n^2$ is non-zero. Let $A$ be a hypersurface local ring of dimension $d\ge 1$ and $I$ an $\m$-primary ideal and $M$ a non-free MCM $A$-module. The second author has previously studied the following polynomial-type functions
\begin{align*}
     n \longmapsto \lambda(\Tor_1^A(M,A/I^{n+1}),\\
     n \longmapsto \lambda(\Ext^1_A(M,A/I^{n+1}),\\
    n\longmapsto \lambda(\Ext^{d+1}_A(A/I^{n+1},M)).
 \end{align*}
 and their corresponding degrees $r_I(M), s^I(M)$ and $e^I(M)$, respectively, as well as the connections among these degrees. He has proved that there exist integers $r_I,s^I,e^I\ge -1$, depending only on $I$ such that for every non-free MCM $A$-module $M$, we have $r_I(M)=r_I$, $s^I(M)=s^I$ and $e^I(M)=e^I$; see \cite[Theorem 1.1, 1.2]{Hypersurface1} and \cite[Theorem 8.6]{Hypersurface2}. He further proved that these three invariants coincide; that is, $r_I=s^I=e^I$; see \cite[Theorem 1.4]{Hypersurface1} and \cite[Theorem 9.12]{Hypersurface2}.
\medskip

In this paper, we establish analogous results for a certain class of non-$\m$-primary ideals in a slightly different setting. 
\begin{setup} \label{setupintro} \normalfont
Let $(A,\m,k)$ be a hypersurface local ring of dimension $d\ge 1$, with residue field $k$ infinite. Let $I$ be a generic complete intersection ideal of height $(d-1)$, that is $IA_P$ is generated by $A_P$-regular sequence of length $(d-1)$ for every minimal prime $P$ of $A/I$. Note that, if $d=1$, then $IA_P=0$ for every minimal prime $P$ of $A/I$. Let $M$ be a non-free MCM $A$-module. We denote the $\operatorname{i}^{\operatorname{th}}$-syzygy of $M$ as $\Omega^iM$. In this paper, we consider the degree of the following polynomial-type functions:
\begin{align*}
    r_I(M)=\operatorname{deg}( n \longmapsto r_I(M,n)=\lambda(\Tor_1^A(M\oplus \Omega M,A/I^{n+1})),\\
     s^I(M)=\text{deg}(n \longmapsto s^I(M,n)=\lambda(\Ext^1_A(M\oplus \Omega M,A/I^{n+1})),\\
   e^I(M)=\text{deg}( n\longmapsto e^I(M,n)=\lambda(\Ext^{d+1}_A(A/I^{n+1},M\oplus \Omega M))).
 \end{align*}
    
\end{setup}
\medskip

We set the degree of the zero polynomial to be $-1$. We show
\medskip

\noindent \textbf{Theorem I.} (Theorem \ref{r_I(M)=rI}) [with hypothesis as in \ref{setupintro}] \phantomsection\label{Theorem I} \textit{There exists an integer $r_I\ge -1$, depending only on $I$, such that if $M$ is any non-free MCM $A$-module, then $r_I(M)=r_I$.}
\noindent
\medskip

For the $\Ext$ functor, we prove an analogous result.
\medskip

\noindent \textbf{Theorem II.} (Theorem \ref{s^I(M)=s^I}) [With hypothesis as in \ref{setupintro}] \phantomsection\label{Theorem II} \textit{There exists an integer $s^I\ge -1$, depending only on $I$, such that if $M$ is any non-free MCM $A$-module, then $s^I(M)=s^I$.}
\medskip

However, for the third function, we restrict our attention to a smaller class of non-free MCM modules.
\medskip

\noindent \textbf{Theorem III.} (Theorem \ref{e^I(M)=e^I}) [With hypothesis as in \ref{setupintro}] \phantomsection\label{Theorem III} \textit{There exists an integer $e^I\ge -1$, depending only on $I$, such that $e^I(M)=e^I$ for every non-free MCM $A$-module $M$ that is free on the punctured spectrum of $A$.}

Finally we show
\medskip

\noindent \textbf{Theorem IV.} (Theorem \ref{ri=si=ei}) [With hypothesis as in \ref{setupintro}] \phantomsection\label{Theorem IV} We have $r_I=s^I$.
\medskip

\textit{Techniques used to prove the results:} We make substantial use of the techniques in \cite{Hypersurface1} and \cite{Hypersurface2}. We first note that the functions $t_I(M,n),s^I(M,n)$ and $e^I(M,n)$ is a function on $\CMS(A)$, the stable category of MCM $A$-modules. We make use of the triangulated structure of the category $\CMS(A)$, see \cite[4.4.1]{cmA}. To obtain the invariants $r_I,s^I$ and $e^I$, we consider the thick subcategory $\CMS_0(A)$ of $\CMS(A)$, consisting of MCM $A$-modules that are free on the punctured spectrum $\Spec^0(A)$ of $A$. A crucial step in our proof is to make use of the fact that $\CMS_0(A)$ admits no nontrivial proper thick subcategories, see \cite[Theorem 6.6]{thickcmA}. We first establish \hyperref[Theorem I]{Theorem I}, \hyperref[Theorem II]{Theorem II} and \hyperref[Theorem III]{Theorem III} for non-free MCM modules belonging to $\CMS_0(A)$. We then extend these results to all non-free MCM $A$-modules by induction on $\dim \underline{\operatorname{Supp}}(M)$. We also make use of the notions of superficial and filter-regular elements.
\medskip

Here is an overview of the contents of the paper. In \hyperref[section 2]{section 2}, we recall the necessary preliminaries and establish three fundamental short exact sequences associated with the three functions under consideration. In \hyperref[section 3]{section 3}, we prove \hyperref[Theorem I]{Theorem I}, \hyperref[Theorem II]{Theorem II} and \hyperref[Theorem III]{Theorem III}, where $M$ is assumed to be free on $\Spec^0(A)$. \hyperref[Section 4]{Section 4} contains the proof of \hyperref[Theorem I]{Theorem I} and \hyperref[Theorem II]{Theorem II}. In the \hyperref[final section]{final section}, we prove \hyperref[Theorem IV]{Theorem IV}.

\section{Notation and Preliminaries} \phantomsection \label{section 2}
In this section we introduce some notation and discuss a few preliminaries which will be used in this paper. Throughout, we shall work primarily under the following assumptions.

\begin{setup} \normalfont \label{notation} Let $(A,\m,k)$ be a hypersurface local ring of dimension $d\ge 1$, with residue field $k$ infinite. Let $I$ be a generic complete intersection ideal of height $(d-1)$, that is $IA_P$ is generated by $A_P$-regular sequence of length $(d-1)$ for every minimal prime $P$ of $A/I$. Note that, if $d=1$, then $IA_P=0$ for every minimal prime $P$ of $A/I$. 
\end{setup}

We provide a few examples of generic complete intersection ideals that are not complete intersection.

\begin{example} \normalfont Let $k$ be an infinite field.
 \begin{enumerate}
     \item Let $A=k[[X,Y,Z]]/(XY-Z^2)$. Then $A$ is a hypersurface local ring of dimension $d=2$. Take $I=x\m=(x^2,xy,xz)$. Note that, $\sqrt{I}=P=(x,z)$ is a prime ideal of height $1$. Now $IA_P=z^2A_P$ and $z^2$ is $A_P$-regular, as $A_P$ is a domain. Thus $I$ is a generic complete intersection of height $1$.
     \item Let $A=k[[X_1,\ldots,X_{d+1}]]/(X_1X_2-X_3^2)$. Then $A$ is hypersurface of dimension $d$. Take $I=(x_4,\ldots,x_{d+1})+x_1\m$. Note that, $\sqrt{I}=P=(x_1,x_3,x_4,\ldots,x_{d+1})$ is a prime ideal of height $d-1$. Now $IA_P=(x_3^2,x_4,x_5,\ldots,x_{d+1})A_P$, where the sequence $x_3^2,x_4,x_5,\ldots,x_{d+1}$ is $A_P$-regular. Hence $I$ is generic complete intersection of height $d-1$. 
     \item Let $A=k[[X,Y]]/(X^2-XY)$. Then $A$ is hypersurface of dimension $1$. Take $I=P=(x)$. Then $I$ is a minimal prime of $A$ and $IA_P=0$.
 \end{enumerate}   
\end{example}

We next fix some notation that will be used in the subsequent discussion.

\begin{notation} \normalfont  For an ideal $J$ of $A$, we denote the variety of $J$ as $V(J)$, the set of all prime ideals of $A$ containing $J$. We also denote the analytic spread of $J$ as $l(J)$, the Krull dimension of the fiber cone  $\mathcal{F}(J)=\bigoplus_{n\ge 0} J^n/\m J^n$. For an $A$-module $Y$, $\Omega^iY$ denotes the ${\operatorname{i^th}}$-syzygy of $Y$. 
    
\end{notation}

We begin our discussion with the following lemma.

\begin{lemma} [with hypothesis as in \ref{notation}] Let $M$ be a non-free MCM $A$-module. Then $\Tor_i^A(M,A/I^{n})$, $\Ext^i_A(M,A/I^{n})$ and $\Ext^j_A(A/I^n,M)$ have finite length for each integer $i\ge1$, $n\ge 1$ and $j\ge d$.
\end{lemma}
\begin{proof}
    Note that, $\operatorname{Supp}(\Tor_i^A(M,A/I^{n}))\subseteq V(I)$. Let $P$ be a non maximal prime ideal containing $I$. Since $\operatorname{ht}(I)=d-1$, so $P$ is a minimal prime of $A/I$. Therefore by hypothesis, $IA_P$ is generated by an $A_P$-regular sequence, which implies $\pdim_{A_P}(A_P/IA_P)<\infty$. Using \cite[Lemma 2.5]{Project1}, we obtain $(\Tor_i^A(M,A/I^n))_P=\Tor_i^{A_P}(M_P,A_P/I^nA_P)=0$ and 
$(\Ext^i_A(M,A/I^n))_P=\Ext^i_{A_P}(M_P,A_P/I^nA_P)=0$. Since $\dim A_P=d-1$, so we have $\Ext^j_{A_P}(A_p/I^nA_P,M_P)=0$ for $j\ge d$. Thus they have finite length.
\end{proof}

As a consequence of the preceding lemma, we may now introduce the following functions.

\begin{notation} \normalfont [with hypothesis as in \ref{notation}] Let $M$ be a non-free MCM $A$-module. Consider the functions 
 \begin{align*}
     n \longmapsto t_I(M,n)=\lambda(\Tor_1^A(M\oplus \Omega M,A/I^{n+1}),\\
     n \longmapsto s^I(M,n)=\lambda(\Ext^1_A(M\oplus \Omega M,A/I^{n+1}),\\
    n\longmapsto e^I(M,n)=\lambda(\Ext^{d+1}_A(A/I^{n+1},M\oplus \Omega M)).
 \end{align*}
   Theodorescu proved that the first two functions are given by polynomial for $n\gg 0$, of degrees $r_I(M)$and $s^I(M)$, respectively and he has also proved that $r_I(M)\le l(I)-1$ and $s^I(M)\le l(I)-1$, see \cite[Corollary 4]{E.Theodorescu}. The second author proved that the third function is of polynomial type of degree $e^I(M)$ and he has also proved that $e^I(M)\le d-1$, see \cite[Corollary 8.5.2]{Hypersurface2}.
 \end{notation}

\begin{remark} \normalfont
        Note that for a free module $F$, we have $t_I(F,n)=s^I(F,n)=e^I(F,n)=0$ for $n\ge 1$. Thus we can assume that $M$ does not have a free summand.
   \end{remark}

It is well known that $\operatorname{ht}J\le l(J)\le \dim (A)$ for every ideal $J$ of $A$. Hence in our setup, we have that the analytic spread of $I$ is either $(d-1)$ or $d$. 

\begin{lemma} [with hypothesis as in \ref{notation}] Suppose $l(I)=d-1$, then $I$ is generated by an $A$-regular sequence of length $(d-1)$. Moreover if $M$ is a MCM $A$-module, then for every integer $i\ge1$, $n\ge1$ and $j\ge d+1$, we have $\Tor_i^A(M,A/I^{n})=\Ext^i_A(M,A/I^n)=\Ext^j_A(A/I^n,M)=0$.
    
\end{lemma}
\begin{proof}
    Let $J$ be a minimal reduction of $I$. Since a parameter ideal has no reduction other than itself, so we have $IA_P=JA_P$ for every minimal prime ideal $P$ of $A/I$. Now $\dim A/J=d-\operatorname{ht}J=d-\operatorname{ht}I=1$ and $\mu(J)=l(I)=d-1$, therefore $A/J$ is CM and $J$ is generated by a regular sequence of length $(d-1)$. Since $J$ is a reduction of $I$, so $\Spec (A/I)=\Spec (A/J)$. Now $(I/J)_P=0$ for every $P\in \Ass(A/J)=\min (A/J)$, which implies $I=J$. So $I^n/I^{n+1}$ is a free $A/I$-module for all $n\ge1$. Hence by using \cite[Lemma 18.2]{Matsumura}, we obtain $\Tor_i^A(M,I^n/I^{n+1})=\Tor_i^{A/I}(M/IM,I^n/I^{n+1})=0$, for all positive integers $i$ and $n$. Next we tensor the exact sequence $0 \longrightarrow
    I^n/I^{n+1}\longrightarrow A/I^{n+1}\longrightarrow A/I^n\longrightarrow 0$, with $M$ to obtain $\Tor_i^A(M,A/I^n)=\Tor_i^A(M,A/I^{n+1})=0$, for all positive integers $i$ and $n$. Hence by induction on $n$, we have $\Tor_i^A(M,A/I^n)=0$ for $i\ge 1$ and $n\ge 1.$

 Since $I$ is generated by regular sequence, so we have $\pdim_A(A/I^n)<\infty$ for $n\ge 1$. Hence by \cite[Lemma 2.5]{Project1} we have $\Ext^i_A(M,A/I^n)=0$. We also have $\Ext^j_A(A/I^n,M)=0$, since $j\ge d+1$.

\end{proof}
Thus, from now on, we assume that $l(I)=d$. Note that if $d=1$, then the above functions are eventually constant.  We examine the case where $d \ge 2$, employing superficial and filter-regular elements.

\begin{point} \normalfont Let $M$ be a MCM $A$-module and $i\ge 1$ an integer. Set $L_i(M)=\bigoplus _{n\ge 0}\Tor_i^A(M,A/I^{n+1})$ and $E^i(M)=\bigoplus _{n\ge 0}\Ext^i_A(M,A/I^{n+1})$. The second author has proved that $L_i(M)$ and $E^i(M)$ are finitely generated graded modules over the Rees algebra $\mathcal{R}(I)=A[Iu]$ for $i\ge1$, see \cite[4.1 and 4.3]{Hypersurface1}.

\end{point}

We now recall the notions of superficial elements and filter-regular elements.

\begin{point} \normalfont
    An element $x\in I$ is $M$-superficial with respect to $I$ if there exists $c$ such that
    $
    (I^{n+1}M:x)\cap I^cM=I^nM
    $
    for all $n\gg 0$. If $\operatorname{grade}(I, M)>0$ then it follows that $x$ is $M$-regular and
    $
    (I^{n+1}M:x)=I^nM
    $
    for $n\gg 0$. If $k$ is infinite then $I$-superficial elements with respect to $M$ exists. In fact in this case, there exists a non-empty open set $U_M$ in the Zariski topology of $I/\mathfrak{m}I$ such that if the image of $x$ is in $U_M$ then $x$ is $I$-superficial with respect to $M$.
\end{point}

\begin{point} \normalfont
    Let $E=\bigoplus_{n\geq 0}E_n$ be a finitely generated graded module over the Rees algebra $\mathcal{R}=A[Iu]$. Assume $E_n$ has finite length for all $n$. There exists $xt\in\mathcal{R}_1$ such that $xu$ is $E$-filter regular, i.e. $(0:_E xu)_n=0$ for $n\gg 0$. In fact in this case, there exists a non-empty open set $U_E$ in the Zariski topology of $I/\mathfrak{m}I$ such that if the image of $x$ is in $U_E$ then $xu$ is $E$-filter regular.
\end{point}

We next establish the following exact sequences, which will play a central role in the subsequent developments.

\begin{point}
    \normalfont Assume $A$ is Gorenstein and $\dim A \geq 2$. Let $M$ be an MCM $A$-module. Let $x\in I$ be such that it is $M\oplus A$-superficial and $xu$ is $L_i(M),E^j(M)$-filter regular for $i=1,2$ and $j=1,2,3$. We note that $(I^{n+1}:x)=I^n$ and $(I^{n+1}M:x)=I^nM$ for $n\gg 0$. Set $B=A/(x)$ and $J=I/(x)$. We have an exact sequence for $n\geq 1$

$$
0\longrightarrow \ker\alpha_n\longrightarrow A/I^n
\xrightarrow{\alpha_n}
A/I^{n+1}\longrightarrow B/J^{n+1}\longrightarrow 0,
$$

where $\alpha_n(a+I^n)=xa+I^{n+1}$. We note that $\ker\alpha_n=(I^{n+1}:x)/I^n=0$ for $n\gg 0$. Set $N=M/xM$. Thus for $n\gg 0$ we have an exact sequence

$$
\begin{aligned}
\operatorname{Tor}_1^A(M,A/I^n)
&\xrightarrow{\alpha_n^1}
\operatorname{Tor}_1^A(M,A/I^{n+1})
\longrightarrow
\operatorname{Tor}_1^B(N,B/J^{n+1})
\longrightarrow \\
M/I^nM
&\xrightarrow{\alpha_n^0}
M/I^{n+1}M
\longrightarrow
N/J^{n+1}N
\longrightarrow 0.
\end{aligned}
$$

We note that $\ker\alpha_n^0=(I^{n+1}M:x)/I^nM=0$ for $n\gg 0$. Furthermore, the map $\alpha_n^1$ is the $n$th-component of the multiplication map by $xu\in\mathcal{R}_1$ on $L_1(M)$. As $xu$ is $L_1(M)$-filter regular, it follows that $\ker\alpha_n^1=0$ for $n\gg 0$. Thus for $n\gg 0$, we have an exact sequence.
\end{point}
\begin{point} \label{f1tor}
    \normalfont $$ 0 \longrightarrow \operatorname{Tor}_1^A(M,A/I^n) \xrightarrow{\alpha_n^1} \operatorname{Tor}_1^A(M,A/I^{n+1}) \longrightarrow \operatorname{Tor}_1^B(N,B/J^{n+1}) \longrightarrow 0. $$
\end{point}
Similarly, as $xu$ is also $E^1(M)$, $E^2(M)$ and $E^3(M)$-filter regular, we have an exact sequence for $n\gg 0$.
\begin{point} \label{f1ext}
    \normalfont $$ 0 \longrightarrow \operatorname{Ext}_A^1(M,A/I^n) \xrightarrow{\beta_n^1} \operatorname{Ext}_A^1(M,A/I^{n+1}) \longrightarrow \operatorname{Ext}_B^1(N,B/J^{n+1}) \longrightarrow 0. $$
\end{point}

\medskip

We next briefly discuss the triangulated category $\CMS(A)$, along with some of its properties, relevant definitions and notations.

 \begin{point} \textbf{The Triangulated category} \normalfont $\underline{\operatorname{CM}}(A)$.\\
  We use \cite{Neeman} for notation on triangulated categories.  Let $(A,\m)$ be a Goresntein local ring. Let $\operatorname{CM}(A)$ denote the full subcategory of finitely generated MCM $A$-modules and let $\operatorname{\underline{CM}(A)}$ denote the stable category of MCM $A$-modules.  Recall that objects in $\operatorname{\underline{CM}(A)}$ are same as objects in $\operatorname{CM}(A)$. However the set of morphisms of $\operatorname{\underline{Hom_A}(M,M')}$ between two MCM $A$-modules $M$ and $M'$ is $=\operatorname{Hom}_A(M,M')/P(M,M')$, where $P(M,M')$ is the set of $A$-linear maps from $M$ to $M'$ which factor through a finitely generated free module. It is well-known that $\operatorname{\underline{CM}(A)}$ is a triangulated category with translation functor $\Omega^{-1}$ (see \cite{cmA}). Also recall that an object $M$ is zero in $\operatorname{\underline{CM}(A)}$ if and only if it is free considered as an $A$-module. Furthermore $M\cong M'$ in  $\operatorname{\underline{CM}(A)}$ there exists finitely generated free modules $F,G$ with $M\oplus F\cong M'\oplus G$ as $A$-modules. A distinguished triangle in $\operatorname{\underline{CM}(A)}$ has the form $X\longrightarrow Y\longrightarrow Z\longrightarrow \Omega^{-1}X$, (for more detailed discussion see \cite[4.7]{cmA} and \cite[2.11]{StableCategory_Goresntein}).
\end{point}

\begin{definition} \normalfont  
\begin{enumerate}
    \item Let $\chi$ be a subcategory of $\CMS(A)$.
\begin{enumerate} [\rm (i)]
    \item We say that $\chi$ is \textit{closed under direct summands} provided that if $M$ is an object of  $\chi$ and $N$ is a direct summand of $M$, then $N\in \chi$.
    \item We say that $\chi$ is \textit{closed under triangles} provided for distinguished triangle $L\longrightarrow M\longrightarrow N\longrightarrow \Omega^{-1}L$ in $\CMS(A)$, if two of $L,M,N$ belong to $\chi$, then so does the third.
    \item A non-empty subcategory of a triangulated category is called \textit{thick} if it is closed under direct summands and triangles. 
\end{enumerate}
    
    \item  \normalfont Let $\mathcal{C}$ be a skeletally small triangulated category with shift
operator $\Sigma$, and let $\Pi(\mathcal{C})$ be the set of isomorphism
classes of objects in $\mathcal{C}$. By a \emph{weak triangle function} on
$\mathcal{C}$, we mean a function
$
\xi\colon \Pi(\mathcal{C}) \longrightarrow \mathbb{Z}
$
such that
\begin{enumerate}
    \item $\xi(X) \geq 0$ for all $X \in \mathcal{C}$.
    
    \item $\xi(0) = 0$.
    
    \item $\xi(X \oplus Y) = \xi(X) + \xi(Y)$ for all $X,Y \in \mathcal{C}$.
    
    \item $\xi(\Sigma X) = \xi(X)$ for all $X \in \mathcal{C}$.
    
    \item If $X \longrightarrow Y \longrightarrow Z \longrightarrow \Sigma X$
    is a triangle in $\mathcal{C}$, then
    $
    \xi(Z) \leq \xi(X) + \xi(Y).
    $
\end{enumerate}

\end{enumerate}

\end{definition}

The following result (essentially an observation) is a crucial ingredient in our proof of \hyperref[Theorem I]{Theorem I}, \hyperref[Theorem II]{Theorem II} and \hyperref[Theorem III]{Theorem III}.
    
\begin{lemma}[with hypothesis as above]  $\ker \xi =\{X|\xi (X)=0\}$ is a thick subcategory of $\mathcal{C}$.
    
\end{lemma}
\begin{proof}
    See \cite[2.3]{RLR}.
\end{proof}

\begin{notation} \normalfont Our primary focus will be on the following subcategory of $\CMS(A)$,
$$\CMS_0(A)=\{M\in \CMS(A)|M \ \operatorname{is\ free \ on}\  \Spec^{0}(A)\}.$$ A notable feature of $\CMS_0(A)$ is that it admits no proper thick subcategories, if $A$ is hypersurface; see \cite[Theorem 6.6]{thickcmA}. For a MCM $A$-module $M\in \CMS(A)$, we define
    $$\underline{\operatorname{Supp}}(M)=\{P\in \operatorname{Spec}(A)|M_P \ \operatorname{is \ not\ }A_P-\operatorname{free}\}.$$ It can easily verified that $\underline{\operatorname{Supp}}(M)=V(\operatorname{ann} \underline{\Hom}(M,M)$. By $\underline{\operatorname{min}}(M)$, we denote the set of minimal primes of $\underline{\operatorname{Supp}}(M)$.
    
\end{notation}

\section{\texorpdfstring{$\CMS_0(A)$}{CMS(A)}} \phantomsection \label{section 3}
In this section, we prove \hyperref[Theorem I]{Theorem I}, \hyperref[Theorem II]{Theorem II}, and \hyperref[Theorem III]{Theorem III} under the assumption that $M$ is free on $\Spec^0(A)$.

\begin{theorem} \label{spec0} [with hypothesis as in \ref{notation}] There exists an integer $r_I\ge -1$, depending only on $I$, such that if $M$ is a nonzero MCM module in $\CMS_0(A)$, then $r_I(M)=r_I$.
    
\end{theorem}

\begin{proof}
    Set $r=\sup\{r_I(M)|M\in \CMS_0(A)\}$. Note that $r\le d-1$. If $r=-1$ then there is nothing left to prove. Assume $r\ge 0$. For $M\in \CMS_0(A)$, we define
    $$\phi(M):=\lim _{n\rightarrow \infty} \frac{r!}{n^r}t_I(M,n).$$
    Clearly $\phi(M)\ge 0$ and  $\phi(M)=0$ iff $r_I(M)<r$. We claim that $\phi$ is a weak triangle function of $\CMS_0(A)$. The first three properties of a weak triangle function are immediate. The fourth property is a direct consequence of the 2-periodicity of M. Let $L\longrightarrow M\longrightarrow N\longrightarrow \Omega^{-1}L$ be a triangle in $\CMS_0(A)$. By the properties of a triangle in $\CMS_0(A)$, there exists a free $A$-module $F$ such that the following sequence $0\longrightarrow M\longrightarrow N\oplus F\longrightarrow \Omega^{-1}L\longrightarrow 0$ is exact.  So for each $i=1,2$, we have the following exact sequences $\Tor_i^A(M,A/I^{n+1}) \longrightarrow \Tor_i^A(N,A/I^{n+1}) \longrightarrow \Tor_i^A(\Omega^{-1},A/I^{n+1})$. Therefore, we have an inequality $t_I(N,n)\le t_I(M,n)+t_I(\Omega^{-1}L,n)$. Thus, $\phi$ is a weak triangle functions on $\CMS_0(A)$. Hence $\operatorname{ker}\phi$ is a thick subcategory of $\CMS_0(A)$. Choose $M\in \CMS_0(A)$ such that $r_I(M)=r$, then $M\notin \operatorname{ker}\phi$. Since, $\CMS_0(A)$ has no proper thick subcategory, see \cite[Theorem 6.6]{thickcmA}, therefore $\operatorname{ker}\phi=0$. Thus the result follows.

\end{proof}

The following theorems follow by a similar argument.

\begin{theorem} [with hypothesis as in \ref{notation}] There exists an integer $s^I\ge -1$, depending only on $I$, such that if $M$ is a nonzero MCM module in $\CMS_0(A)$, then $s^I(M)=s^I$.   
\end{theorem}

We provide a sketch of the proof of the following theorem.

\begin{theorem} \label{e^I(M)=e^I} [with hypothesis as in \ref{notation}] There exists an integer $e^I\ge -1$, depending only on $I$, such that if $M$ is a nonzero MCM module in $\CMS_0(A)$, then $e^I(M)=e^I$.
    
\end{theorem}
\begin{proof}
    Set $e=\sup\{e^I(M)|M\in \CMS_0(A)\}$. Note that $e\le d-1$. If $e=-1$ then there is nothing left to prove. Assume $e\ge 0$. For $M\in \CMS_0(A)$, we define
    $$\psi(M):=\lim _{n\rightarrow \infty} \frac{e!}{n^e}e^I(M,n).$$
    Clearly $\psi(M)\ge 0$ and  $\psi(M)=0$ iff $e^I(M)<e$. We claim that $\psi$ is a weak triangle function of $\CMS_0(A)$. The first three properties of a weak triangle function are immediate. The fourth property is a direct consequence of the 2-periodicity of M. Let $L\longrightarrow M\longrightarrow N\longrightarrow \Omega^{-1}L$ be a triangle in $\CMS_0(A)$. By the properties of a triangle in $\CMS_0(A)$, there exists a free $A$-module $F$ such that the following sequence $0\longrightarrow M\longrightarrow N\oplus F\longrightarrow \Omega^{-1}L\longrightarrow 0$ is exact.  So for each $j=d+1,d+2$, we have the following exact sequences $\Ext^j_A(A/I^{n+1},\Omega^{-1}L) \longrightarrow \Ext_A^j(A/I^{n+1},N) \longrightarrow \Ext_A^j(A/I^{n+1},M)$. Therefore, we have an inequality $e^I(N,n)\le e^I(M,n)+e^I(\Omega^{-1}L,n)$. Thus, $\psi$ is a weak triangle functions on $\CMS_0(A)$. Hence $\operatorname{ker}\psi$ is a thick subcategory of $\CMS_0(A)$. Choose $M\in \CMS_0(A)$ such that $e^I(M)=e$, then $M\notin \operatorname{ker}\psi$. Since, $\CMS_0(A)$ has no proper thick subcategory, see \cite[Theorem 6.6]{thickcmA}, therefore $\operatorname{ker}\psi=0$. Thus the result follows.

\end{proof}

\section{Proof of Theorem I and II} \phantomsection \label{Section 4}
In this section, we present proofs of \hyperref[Theorem I]{Theorem I} and \hyperref[Theorem II]{Theorem II}.

\begin{theorem} \label{r_I(M)=rI}
    [with hypothesis as in \ref{notation}] Assume $\dim A=d\ge 2$, then there exists an integer $r_I\ge -1$, depending only on $I$ such that if $M$ is any non-free MCM $A$-module, then $r_I(M)=r_I$.
\end{theorem}
\begin{proof}
 Theorem \ref{spec0} yields that there exists an integer $r_I\ge-1$, depending only on $I$, such that if $X$ is any non-free MCM $A$-module in $\CMS_0(A)$, then $r_I(X)=r_I$. Let $M$ be a non-free MCM $A$-module. We claim that $r_I(M)=r_I$. We proceed by induction on $\dim \underline{\operatorname{Supp}}(M)$. If $\dim \underline{\operatorname{Supp}(M)}=0$, then $M\in \CMS_0(A)$ and therefore $r_I(M)=r_I$.

 Assume $\dim\underline{\operatorname{Supp}(M)}>0$. Since $L_1(M)_n,L_2(M)_n$ have finite length for all $n$ and $L_1(M),L_2(M)$ are finitely generated $A[Iu]$-modules, so there exists an integer $\gamma\gg0$ such that $\m^{\gamma}L_i(M)_n=0$ for all $n$ and for $i=1,2$. The 2-periodicity of $M$ yields that $\m^{\gamma}L_i(M)_n=0$ for all  $n\ge0$ and $i\ge1$. Pick
$$x\in \m^{\gamma} \setminus (\bigcup_{P\in \underline{\operatorname{min}}(M) \cup \operatorname{Ass(M)}}P ) .$$
Let $M \xlongrightarrow{x} M \longrightarrow N\longrightarrow\Omega^{-1}(M)
$ be a triangle in $\CMS(A)$. From the construction, it is clear that $\underline{\operatorname{Supp}}(N)\subseteq \underline{\operatorname{Supp}}(M)\cap V(xA)$. So by the choice of $x$, we have $\dim \underline{\operatorname{Supp}}(N)\le \dim \underline{\operatorname{Supp}}(M)-1$. Also it can be easily checked that $N$ is not free. By induction hypothesis we have $r_I(N)=r_I$. From the structure of triangles in $\CMS(A)$, we have an exact sequence $0\longrightarrow F \longrightarrow N \longrightarrow M/xM\longrightarrow 0$, with $F$-free, see \cite[4.4.1]{cmA}. Tensoring this exact sequence with $A/I^n$, we obtain $\Tor_1^A(\Omega N,A/I^n)=\Tor_2^A(N,A/I^n)=\Tor_2^A(M/xM,A/I^n)$ and $\Tor_1^A(N,A/I^n)=\Tor_3^A(N,A/I^n)=\Tor_3^A(M/xM,A/I^n)$. So we have $$t_I(N,n)=\lambda(\Tor_2^A(M/xM,A/I^n))+\lambda(\Tor_3^A(M/xM,A/I^n)).$$
Next we tensor the exact sequence $0\longrightarrow M \xlongrightarrow{x} M\longrightarrow M/xM \longrightarrow 0$,  with $A/I^n$ to obtain the following exact sequence for $i=2,3$ 
$$0\longrightarrow \Tor_i^A(M,A/I^n) \longrightarrow \Tor_i^A(M/xM,A/I^n) \longrightarrow \Tor_{i-1}^A(M,A/I^n) \longrightarrow 0.$$ 
So we have 
$$\lambda(\Tor_2^A(M/xM,A/I^n))=t_I(M,n)=\lambda(\Tor_3^A(M/xM,A/I^n)).$$
This finally yields $t_I(N,n)=2t_I(M,n)$, which implies $r_I(M)=r_I(N)=r_I$.
\end{proof}

 Similarly we can prove the following theorem.
 \begin{theorem} \label{s^I(M)=s^I}
 [with hypothesis as in \ref{notation}] Assume $\dim A=d\ge 2$, then there exists an integer $s^I\ge -1$, depending only on $I$ such that if $M$ is any non-free MCM $A$-module, then $s^I(M)=s^I$.    
 \end{theorem}

\section{Proof of Theorem IV} \phantomsection \label{final section}
We conclude by proving \hyperref[Theorem IV]{Theorem IV}. The following lemma is essential for the proof of our next theorem.

\begin{lemma} \label{gcimodsup}
    Let $(A,\m,k)$ be a CM local ring of dimension $d\ge 2$ with residue field $k$ infinite and $I$ be a generic complete intersection ideal of height $(d-1)$. Suppose $x\in I$ is an $A$-superficial element, then $I/xA$ is a generic complete intersection of height $(d-2)$.
\end{lemma}
\begin{proof}
Since $x\in I$ is $A$-regular, therefore $\operatorname{ht}(I/xA)=d-2$. Let $\mathcal{P}$ be a minimal prime of $I/xA$, then there exists a minimal prime $P$ of $I$ such that $x\in P$ and $\mathcal{P}=P/xA$. Now $x\in IA_P$ is $A_P$-superficial and $IA_P$ is $PA_P$-primary. So there exists an $A_P$-superficial sequence $x=x_1,x_2,\ldots,x_{d-1}$ in $IA_P$ such that it generates a minimal reduction of $IA_P$. By hypothesis $IA_P$ is a parameter ideal, which implies $IA_P=(x,x_2,\ldots,x_{d-1})A_P$. Finally we have $$(\frac{I}{xA})_{P}=\frac{IA_P}{xA_P}=(x_2,\ldots,x_{d-1})A_P,$$ 
where $x_2,\ldots,x_{d-1}$ is an $A_P$-regular sequence.
\end{proof}

Note that if $A$ is a hypersurface  and $I$ is generic complete intersection, then if we go mod an $A$-superficial element $x\in I$, then the quotient ring $B=A/xA$ is no longer a hypersurface, however it is a complete intersection and $I/xA$ is still generic complete intersection. We are now in a position to prove the following theorem. To this end, we first state a preliminary result.
\begin{proposition} \label{tor0iffext0CI}
    Let $(A,\m)$ be a complete intersection local ring. For finitely generated $A$-modules $V,W$ the following are equivalent.
    \begin{enumerate} \normalfont
        \item $\Tor_{i\gg 0}^A(V,W)=0$,
        \item $\Ext^{i\gg 0}_A(V,W)=0$,
        \item $\Ext^{i\gg 0}_A(W,V)=0$.
    \end{enumerate}
\end{proposition}
\begin{proof}
    Follows directly from \cite[Theorem III]{CILL}.
\end{proof}

We are now in a position to prove the following theorem.

\begin{theorem} \label{ci,ri=si}
Let $(A,\m,k)$ be a complete intersection of dimension $d\ge1$, with residue field $k$ infinite and $I$ a generic complete intersection ideal of height $(d-1)$. Suppose $M$ is a non-free MCM $A$-module with bounded Betti numbers, then we have $r_I(M)=s^I(M)$.
\end{theorem}
\begin{proof}
    We may assume that $M$ has no free summands. Since $M$ has bounded Betti numbers, it follows that $M$ is 2-periodic, (this a direct consequence of \cite[9.2.1]{IFR}).
    
    We first claim that $r_I(M)=-1$ iff $s^I(M)=-1$. Suppose $r_I(M)=-1$. So $t_I(M,n)=0$ for $n\gg 0$, which implies $\Tor_1^A(M,A/I^n)=0=\Tor_1^A(\Omega M,A/I^n)$ for $n\gg 0$. As $M$ is 2-periodic, we have $\Tor_i^A(M,A/I^n)=0$ for all $i\ge 1$ and $n\gg 0$. So by \ref{tor0iffext0CI}, we have  $\Ext^i_A(M,A/I^n)=0$ for $i\gg 0$ and $n\gg 0$. The 2-periodicity of $M$ implies that $\Ext^i_A(M,A/I^n)=0$ for all $i\ge1$ and $n\gg 0$, which yield $s^I(M)=-1$. The other directions can be established in a similar manner by using \ref{tor0iffext0CI}.
    
    We proceed by induction of $d$. If $d=1$, then we have $r_I(M),s^I(M)\le 0$. So we are done in this case. Assume $d\ge 2$. We can assume that both $r_I(M),s^I(M)\ge 0$. Let $x\in I$ is $A\oplus M$-superficial such that $xu\in A[Iu]_1$ is $L_i(M),E^j(M)$-filter regular for $i=1,2$ and $j=1,2,3$. Now $B=A/xA$ is a complete intersection of dimension $(d-1)$ and $N=M/xM$ is a non-free MCM $B$-module with bounded Betti numbers. By \ref{gcimodsup}, we have $J=I/xA$ is a generic complete intersection ideal of $B$ and $\operatorname{ht}J=d-2$. Thus by induction hypothesis we have $r_J^B(N)=s^J_B(N)$. Now making use of the assumptions on the element $x$ and the exact sequences of \ref{f1tor} and  \ref{f1ext}, we obtain $r_J^B(N)=r_I^A(M)-1$ and $s^J_B(N)=s^I_A(M)-1$. Thus we have $r_I(M)=s^I(M)$.
\end{proof}

We have proved that there exist integers $r_I,s^I \ge-1$, depending only on $I$, such that for any non-free MCM $A$-module $M$, we have $r_I(M)=r_I$ and $s^I(M)=s^I$. The following theorem establishes that these two invariants are, in fact, equal.

\begin{theorem} \label{ri=si=ei} [with hypothesis as in \ref{notation}] We have $r_I=s^I$.
    
\end{theorem}
\begin{proof}
Let $M$ be a non-free MCM $A$-module. Then we have $r_I(M)=r_I$ and $s^I(M)=s^I$. Since $M$ is 2-periodic, the result follows from Theorem \ref{ci,ri=si}.  
\end{proof}

\providecommand{\bysame}{\leavevmode\hbox to3em{\hrulefill}\thinspace}
\providecommand{\MR}{\relax\ifhmode\unskip\space\fi MR }
\providecommand{\MRhref}[2]{
  \href{http://www.ams.org/mathscinet-getitem?mr=#1}{#2}
}

\end{document}